\documentclass{zariski}
\newtheorem{goal}[theorem]{Goal}

\title{Cohomology in Synthetic Stone Duality}

\begin{document}

\author{Felix Cherubini, Thierry Coquand, Freek Geerligs and Hugo Moeneclaey}

\maketitle

\begin{abstract}
  Clausen and Scholze \cite{Scholze} introduced light condensed sets, the sheaves on the site of light profinite sets, as an alternative to topological spaces.
Synthetic Stone duality, introduced in \cite{synthetic-stone-duality}, extends homotopy type theory by four axioms that hold in the higher topos of light condensed anima, and so gives a language for reasoning internally about it. In that work it was shown that $H^1(S,\Z) = 0$ for $S$ a Stone space, that $H^1(X,\Z)$ for $X$ compact Hausdorff can be computed by \v{C}ech cohomology, and that $H^1(\mathbb{I},\Z) = 0$ for the unit interval $\mathbb{I}$.
We extend these results by elementary internal reasoning to cohomology in all degrees, with coefficients in families of countably presented abelian groups that may vary over the space; in degree $1$ the coefficient groups need not be abelian. These are synthetic analogues of results of Dyckhoff \cite{dyckhoff76,dyckhoff76-1}, which Scholze uses to compare condensed and sheaf cohomology of compact Hausdorff spaces. We show this implies deloopings of countably presented groups, and more generally Postnikov complete types with countably presented homotopy groups, are local with respect to the unit interval.
Our main tool is a form of Scott continuity, which also allows us to show that all the axioms of Barton and Commelin's condensed type theory \cite{bc24} hold in synthetic Stone duality.

\end{abstract}

\tableofcontents

\section{Introduction}
Clausen and Scholze \cite{Scholze} introduced \emph{light condensed sets}. One
guiding intuition is that a compact Hausdorff space should be resolved by
profinite ones: it admits a surjection from a profinite space, and indeed a
semi-simplicial resolution by such spaces \cite{dyckhoff76-1}, along which its
cohomology can be computed.
This intuition is captured by using light condensed
sets, which are defined as the sheaves on the site of light profinite sets, i.e.\ of sequential limits of finite sets, for
the topology generated by finite jointly surjective families. Light condensed
sets form a topos, and light condensed anima form a higher topos; both carry an
internal language. \emph{Synthetic Stone duality} (SSD), introduced in
\cite{synthetic-stone-duality}, is an attempt to axiomatise what can be stated
and proved internally about light condensed anima: it extends homotopy type
theory by four axioms abstracted from properties of this higher
topos.\footnote{These axioms are consistent: a model has been constructed in
recent work of Coquand, H\"ofer and Sattler \cite{coquand-hofer-sattler},
building on \cite{CRS21}, and this is done in a constructive metatheory.} In SSD one reasons from these axioms alone and the
site never appears. Stone spaces are the types that are merely sequential limits
of finite types, overtly discrete types the ones that are merely sequential
colimits of finite types, and compact Hausdorff spaces the quotients of Stone
spaces by closed equivalence relations --- the intuition above, turned into a
definition. These classes are closed under $\Sigma$-types, so that a family of
Stone spaces indexed by a Stone space has a Stone total space; this is what lets
the whole development below be carried out for families rather than for single
spaces. Moreover no continuity condition is ever imposed or verified, since every
map is automatically continuous \cite{synthetic-stone-duality}.

In this paper we give an internal derivation of results of Dyckhoff
\cite{dyckhoff76,dyckhoff76-1} on the cohomology of compact Hausdorff spaces,
which in the condensed setting are proved externally \cite[Theorem
3.2]{Condensed}. The central point is that $H^n(S,\Z) = 0$ for all $n > 0$ when
$S$ is a Stone space, the internal counterpart of a profinite set;
everything else follows from this by a \v{C}ech argument. A key idea in the proof
of this vanishing is due to David W\"arn, who used it in the setting of synthetic
algebraic geometry to show that $H^n(X,\mathcal{O}_X) = 0$ for $n > 0$ and $X$
affine (unpublished). The two settings are closely analogous: Stone spaces
correspond to affine schemes and compact Hausdorff spaces to separated schemes,
the latter being singled out here by the requirement that their identity types be
closed, as separated schemes are by a closedness condition on the diagonal. In \cite[Section 5]{synthetic-stone-duality} this was carried
out in degree $1$ and with constant coefficients $\Z$: it was shown that
$H^1(S,\Z) = 0$ for $S$ Stone, that $H^1(X,\Z)$ for $X$ compact Hausdorff can be
computed by \v{C}ech cohomology, and that $H^1(\I,\Z) = 0$ for the unit interval
$\I$. Here we prove the general form of these results, with coefficients that may
vary over the space. Writing $\AbGroup_{\ODisc}$ for the type of overtly discrete
abelian groups --- equivalently, by \Cref{overtly-discrete-countably-presented},
of countably presented abelian groups --- we obtain:

\begin{itemize}
\item for $S$ Stone and $A : S \to \AbGroup_{\ODisc}$, we have $H^n(S,A) = 0$ for
  all $n \geq 1$ (\Cref{vanishing-cohomology-stone}), and likewise $H^1(S,G) = 0$
  for a dependent overtly discrete group $G$ which need not be abelian
  (\Cref{vanishing-first-stone});
\item for $X$ compact Hausdorff and $q : S \twoheadrightarrow X$ a surjection with
  $S$ Stone, writing $S(x)$ for the fiber $q^{-1}(x)$, the group $H^n(X,A)$ is
  naturally isomorphic to the $n$-th cohomology group $\check{H}^n(X,S,A)$ of the complex
  \[\Pi_{x:X}A(x)^{S(x)} \to \Pi_{x:X}A(x)^{S(x)^2} \to
    \Pi_{x:X}A(x)^{S(x)^3} \to \cdots\]
  (\Cref{cech-and-sheaf-agree});
\item the unit interval is acyclic (\Cref{cohomology-I}): every map from $\I$ to
  an overtly discrete type is constant, $H^1(\I,G) = 0$ for any overtly discrete group $G$ and $H^n(\I,A) = 0$ for
  any $n \geq 1$ and overtly discrete abelian group $A$.
\end{itemize}

The theorems of Dyckhoff at issue are the following. In \cite{dyckhoff76-1} he
constructs, for any space $X$, a semi-simplicial resolution $P_\bullet X \to X$ by
extremally disconnected spaces,\footnote{These are the projective objects among
compact Hausdorff spaces, by a theorem of Gleason \cite{gleason58}. In our
setting the resolution is instead by arbitrary Stone spaces, and no projectivity
is needed: the higher cohomology of any Stone space already vanishes
(\Cref{vanishing-cohomology-stone}).} and shows that
for $X$ paracompact Hausdorff the cohomology $H^\ast(X,S)$ with coefficients in an
abelian sheaf $S$ is that of the complex $\mathrm{Hom}_X(P_\bullet X, S)$. It is
\cite[Theorem 3.11]{dyckhoff76} that Scholze appeals to in \cite[Theorem
3.2]{Condensed} in order to identify, for $X$ compact Hausdorff, the cohomology of
$X$ computed in the topos of condensed sets with the cohomology computed from a simplicial hypercover by
profinite sets. Our results are
the internalisation of this step, since $H^n(X,A)$ is by definition
cohomology computed in the topos. The statements themselves are classical; what
is new here is that they are obtained internally, by elementary reasoning about
towers of finite types in a language where a compact Hausdorff space is simply a
type, rather than through projective resolutions and extremally disconnected
covers. They are also more general than the ones we started from, since the
coefficients may be a family $A : X \to \AbGroup_{\ODisc}$ varying over the
space --- which is the form in which the internal language states such things in
any case, as internal quantification ranges over families.

That this can be carried out at all depends on the higher types of homotopy type
theory. Cohomology has a direct definition there, $H^n(X,A) =
\propTrunc{\Pi_{x:X}\K(A(x),n)}_0$, with no resolutions and no derived functors,
and it can be used to prove theorems of ordinary algebraic topology
\cite{hott,evan-master-thesis}. The higher types also let us define a \emph{shape}
modality, by nullifying the interval, that is, by localising at the map $\I \to
\unit$ \cite{modalities}; this is how Shulman
\cite{shulman-Brouwer-fixed-point} obtains the shape modality of real-cohesive
homotopy type theory, as nullification at $\R$. In synthetic Stone duality it is
studied by Rashid \cite{rashid-borsuk-ulam}, who uses it to characterise $\R$ in
terms of the modal unit of the topological circle, and to prove the
two-dimensional Borsuk--Ulam theorem. What \Cref{cohomology-I} provides
is a large supply of modal types for it. Overtly discrete types are $\I$-local,
and so are $\B G$ for $G$ an overtly discrete group and $\K(A,n)$ for $A$ an
overtly discrete abelian group (\Cref{delooping-I-local}); more generally, every
Postnikov complete type whose set of connected components and homotopy groups are
overtly discrete is $\I$-local
(\Cref{postnikov-I-local}). This needs the vanishing of $H^n(\I,A)$ in all
degrees and for overtly discrete coefficients, which is what is proved here: in
\cite{synthetic-stone-duality} only the case $n = 1$ with coefficients $\Z$ was
available. It is likewise the vanishing of $H^1(\I,G)$ for $G$ overtly discrete
and not necessarily abelian that implies that $\B G$ is $\I$-local, which is what justifies
the effort spent on non-abelian cohomology in degree $1$.

The technical engine behind these computations is a form of Scott continuity,
which is suggested by the work of Barton and Commelin \cite{bc24}, where it is
one of the axioms, and which we develop in
\Cref{scott-continuity-for-cohomology}. In its general form
(\Cref{eine-scott-continuity-stone} and \Cref{scott-continuity-chaus}), which
was suggested to us by Reid Barton, it says
that the functor $\Pi$, sending a compact Hausdorff space $C$ together with a
family $I : C \to \ODisc$ to $\Pi_{x:C}I(x)$, commutes with sequential colimits.
Two special cases are used constantly: $\mathrm{colim}_i \Pi_{x:S}I_i(x) =
\Pi_{x:S}\,\mathrm{colim}_i I_i(x)$ for $S$ Stone
(\Cref{scott-continuity-right}), and $\mathrm{colim}_k(S_k \to I) = (\lim_k S_k
\to I)$ for $I$ overtly discrete (\Cref{scott-continuity-left}). The name is
justified by the following consequence: any map $(\Pi_{k:\N}S_k) \to I$ from a
countable product of Stone spaces into an overtly discrete type merely factors
through a finite sub-product $\Pi_{k<n}S_k$. Together with Tychonov's theorem and
its dual --- a product of overtly discrete types indexed by a Stone
space is overtly discrete (\Cref{tychonov-dual-stone}) --- and with the closure
properties of \Cref{stone-spaces} and \Cref{overtly-discrete-types}, this allows
us to verify \emph{all} their axioms in SSD (\Cref{barton-commelin}), of which
only some were obtained in \cite{synthetic-stone-duality}. Their theory is itself
an axiomatisation of the internal language, postulating at the level of sets two
classes of types with good closure properties which interact in this way; so what
is at stake here is not an internalisation but a comparison between two synthetic
accounts of the same situation. What it gives us is that everything proved in
their system is available in SSD, with their two classes interpreted as the
overtly discrete types and the compact Hausdorff spaces --- and, since SSD is formulated
in homotopy type theory rather than at the level of sets, that this can be
combined with the higher types on which the definition of cohomology rests.

Not everything can be obtained this way. Central to the work of Clausen and
Scholze is the internal projectivity of the free abelian group $\Z[\Noo]$ on the
generic convergent sequence, and W\"arn \cite{warn2024} has shown that this
property is not stable under base change to a slice. So ``$\Z[\Noo]$ is a
projective abelian group'' does not hold in the internal language, and the
property Clausen and Scholze use has to be established externally, in a
classical metatheory.

\paragraph{Organisation.} \Cref{scott-continuity-for-cohomology} is
preceded by generalities on Stone spaces (\Cref{stone-spaces}) and overtly
discrete types (\Cref{overtly-discrete-types}), and is followed by
\Cref{barton-commelin}, where Scott continuity is extended to compact Hausdorff
spaces so as to obtain the Barton--Commelin axioms; a reader interested only in
the cohomological results may skip that last subsection. The cohomology proper
begins with non-abelian coefficients over Stone and compact Hausdorff spaces
(\Cref{first-cohomology-stone-chaus}), continues with the vanishing of higher
cohomology for Stone spaces (\Cref{vanishing-stone}) and the comparison with
\v{C}ech cohomology for compact Hausdorff spaces (\Cref{cech-sheaf-agree-section}), and ends with the
acyclicity of the unit interval and its consequences for $\I$-local types
(\Cref{interval-acyclic}). The appendices contain results that hold in plain
homotopy type theory, without the axioms of synthetic Stone duality: the
comparison between non-abelian cohomology in degree $1$ and \v{C}ech cocycles
(\Cref{app-non-abelian-cech}), a criterion under which higher cohomology and
\v{C}ech cohomology agree (\Cref{app-abelian-cech}), and combinatorial results on
the cochain complex of an interval (\Cref{combinatorialIntervalSection}).

\paragraph{Prerequisites.} This paper is not self-contained: we assume
familiarity with \cite{synthetic-stone-duality}, whose axioms and basic results
we use freely. In \Cref{stone-spaces} and \Cref{overtly-discrete-types} we recall,
sometimes in slightly rephrased or extended form, only those results that are
needed later, and refer to \cite{synthetic-stone-duality} for their proofs.

\section{Scott continuity}
The goal of this section is to prove that the axioms of Barton-Commelin's condensed type theory hold in synthetic Stone duality. Sections \ref{stone-spaces} and \ref{overtly-discrete-types} contain generalities on Stone spaces and overtly discrete types. \Cref{scott-continuity-for-cohomology} contains the proof of Barton-Commelin's axioms restricted to Stone spaces, which is the only case required for our cohomology computations. \Cref{barton-commelin} contains the proof of the axioms proper, meaning it extends results from \Cref{scott-continuity-for-cohomology} to compact Hausdorff spaces. It can be skipped by readers only interested in the cohomology results.

\begin{remark}[On notation]
  \item We will use the phrase ``tower'' to refer to both an $(\N , \geq)$- and $(\N, \leq)$-indexed diagram in some category. The reader can determine which is meant depending on whether we take a limit or colimit. 
  \item For $(C_n)_{n:\N}$ some tower with a limit, we may denote the limit as $C$. We will denote $x\mapsto x_k$ both for the projection maps $C \to C_k$ and any $C_l \to C_k$ with $l\geq k$.
  \item 
  If $(I_n)_{n:\N}$ is some tower with a colimit, we may denote $I$ for the colimit, we may use $i\mapsto [i]$ both for the inclusion maps $I_n \to I$ and $I_n \to I_m$ with $n\leq m$. 
\item If $(C_n(x))_{n:\N}$ is any tower depending on some $x:X$, we may denote $C(x)$ for the limit or colimit if this is unambiguous in context. 
\item If $(p_k:C_k \to D_k)_{k:\N}$ is a map of towers, we may also denote $p:C \to D$ to denote the induced map between limits or colimits. 
\item If $S$ is a set and $P$ an $S$-indexed family of propositions, we may denote $\{s:S\ |\ P(s)\}$ for the $\Sigma$-type $\Sigma_SP$. 
\end{remark} 

\subsection{Stone spaces}
\label{stone-spaces}

We recall generalities about Stone spaces. Most results come from \cite{synthetic-stone-duality}. 

\begin{definition}
A type is a Stone space if it merely is a sequential limit of finite types.

Propositions that are Stone are called closed.
\end{definition}

\begin{remark}
  The definition of Stone spaces above is equivalent to the definition of Stone spaces as spectrum of countably presented boolean algebras given in \cite{synthetic-stone-duality} by Lemmas 3.1 and 3.2 from \cite{synthetic-stone-duality}. We use this alternative definition to emphasize the duality between Stone spaces and overtly discrete types. Indeed overtly discrete types will be defined as sequential colimits of finite types in \Cref{dfnODisc}.
  The definition of closed propositions above is equivalent to that of $\mathbb N$-indexed conjunctions of decidable propositions given in \cite{synthetic-stone-duality} by Corollary 3.9 of \cite{synthetic-stone-duality}. 
\end{remark}

\begin{definition}
  We say a class of types $\mathcal C$ has local choice if for any $X:\mathcal C$, and $P$ a family of types over $X$ with $\Pi_{x:X} \| P(x)\| $, there merely exists some $Y:\mathcal C$ and surjection $q: Y \twoheadrightarrow X $ such that $\| \Pi_{y:Y} P (q(y))\|$. 
\end{definition}

\begin{proposition}\label{Stone-closure}
We have the following:

\begin{enumerate}[(i)]
  \item\label{Stone-finite} Finite types are Stone spaces.
  \item\label{Stone-id-Sigma} Stone spaces are stable under identity types and $\Sigma$-types.
  \item\label{Stone-seqLimits} Stone spaces are stable under sequential limits.
  \item\label{Stone-choice} Stone spaces have local choice.
  \item\label{Stone-bounded} Any map from a Stone space into $\N$ is bounded by a maximum value.
\end{enumerate}
\end{proposition}

\begin{proof}
  \ref{Stone-finite} is clear. \ref{Stone-id-Sigma} is Lemma 3.10 and Theorem 4.18 of \cite{synthetic-stone-duality}. \ref{Stone-seqLimits} follows from the observation that countably presented Boolean algebras are closed under sequential colimits and Stone duality. \ref{Stone-choice} and \ref{Stone-bounded} are Axiom 3 and Lemma 3.6 of \cite{synthetic-stone-duality} respectively. 
\end{proof}

Next we give two compactness results for Stone spaces. The first one is used as a definition of compactness in synthetic topology \parencite[Definition 2.5]{lesnik2021synthetictopologyconstructivemetric}, while the second one is closer to the usual topological formulation of compactness.

\begin{lemma}\label{compact-hausdorff-compact}
Assume given a Stone space $S$ and an open subset $U\subseteq S$. Then the proposition $\forall(x:S).\, x\in U$ is open.
\end{lemma}

\begin{proof}
This is Corollary 4.4 of \cite{synthetic-stone-duality}.
\end{proof}

\begin{lemma}\label{compact-hausforff-countable-cover}
Assume given $S:\Stone$ and $(U_i)_{i:\N}$ open subsets of $S$ such that $U_i\subseteq U_{i+1}$ for all $i:\N$. 
If we have that $\bigcup_{i:\N}U_i = S$, then there exists a $k$ such that $U_k=S$.
\end{lemma}

\begin{proof}
By local choice we have a surjective map $f: T \to S$
such that $\Pi_{x:T} \Sigma_{i:\N}\, f(x)\in U_i$. By boundedness there is $k:\N$ such that $f(x)\in U_k$ for all $x:T$
and then we conclude by surjectivity of $f$.
\end{proof}

Next we give a finite approximation result for surjections between Stone spaces, which will be key in showing the vanishing of the first cohomology groups of Stone spaces.

\begin{lemma}\label{finite-approximation-stone-surjection-cohomology}
Assume given $S:\Stone$ and $T:S\to \Stone$ such that $\Pi_{x:S}\, \propTrunc{T(x)}$. Then there exists families $(T_k: S\to \Stone)_{k:\N}$ with maps $(d_k:\Pi_{x:S}\, T_{k+1}(x)\to T_k(x))_{k:\N}$ such that:

\begin{itemize} 
\item For all $x:S$ we have $\mathrm{lim}_k\, T_k(x) = T(x)$.
\item For all $k:\N$ we have $\propTrunc{\Pi_{x:S}\, T_k(x)}$.
\end{itemize}
\end{lemma}

\begin{proof}
  By \Cref{Stone-closure}, the total space $\Sigma_S T$ is Stone. As the projection $\pi: \Sigma_S\, T \to S$ is  assumed surjective, by Remark 3.4 of \cite{synthetic-stone-duality} 
we can write $\pi$ as a sequential limit of surjections $\pi_k : Q_k\twoheadrightarrow S_k$ between finite sets. 
We define $T_k(x)$ as $\pi_k^{-1}(x_k)$ which is indeed a Stone space as it is a closed subset of a finite set by Corollary 3.12 of \cite{synthetic-stone-duality}.
  Since taking fibers and limits commute we get $\lim_k\, T_k(x) = T(x)$.
  Since any $\pi_k$ is a surjection between finite sets we merely have $s_k: \Pi_{x:S_k}\, \pi_k^{-1}(x)$, 
  from which we get $x\mapsto s_k(x_k) : \Pi_{x :S}\, T_k(x)$. 
\end{proof}

\subsection{Overtly discrete types}
\label{overtly-discrete-types}

Here we give generalities on overtly discrete types. Most results come from \cite{synthetic-stone-duality}.

\begin{definition}\label{dfnODisc}
A type is overtly discrete if it merely is a sequential colimit of finite types.
An overtly discrete proposition is called open. 
\end{definition}
\begin{remark}
  The definition of open propositions above is equivalent to that of $\mathbb N$-indexed disjunctions of decidable propositions given in \cite{synthetic-stone-duality} by Lemma 2.8 of \cite{synthetic-stone-duality}. 
\end{remark}

\begin{definition}
A type is countable if it merely is a decidable subset of $\N$.
\end{definition}

\begin{remark}\label{overtly-discrete-countably-presented}
  In Corollary 2.14 of \cite{synthetic-stone-duality}, it is shown that a Boolean algebra is countably presented if and only if it is overtly discrete. Such a result holds if we replace ``Boolean algebra'' by any finitary algebraic notion, such as groups or abelian groups. The following lemma can be intuitively understood as stating that overtly discrete types are precisely countably presented sets. 
\end{remark}
\begin{lemma}\label{overtly-discrete-colimit-finite}
Let $X$ be a type, the following are equivalent:

\begin{enumerate}[(i)]
\item $X$ is overtly discrete.
\item $X$ is a quotient of a countable type by an open equivalence relation.
\end{enumerate}
\end{lemma}

\begin{proof}
This is Lemma 2.12 of \cite{synthetic-stone-duality}.
\end{proof}

Now we give the stability properties enjoyed by overtly discrete types. In Barton-Commelin's condensed type theory, a class of types called overtly discrete types enjoying these properties is assumed given.

\begin{proposition}\label{overtly-discrete-closure}
We have the following:

\begin{enumerate}[(i)]
  \item\label{ODisc-finite} Finite types are overtly discrete.
  \item\label{ODisc-id-sigma} Overtly discrete types are stable under identity types and $\Sigma$-types.
  \item\label{ODisc-seqcolim} Overtly discrete types are stable under sequential colimits.
  \item\label{ODisc-quotient} Overtly discrete types are stable under quotients by open equivalence relations.
  \item\label{ODisc-choice} Overtly discrete types have local choice.
\end{enumerate}
\end{proposition}

\begin{proof}
  \ref{ODisc-finite} is clear, \ref{ODisc-id-sigma} and \ref{ODisc-seqcolim} are Lemmas 2.7 and 2.6 of \cite{synthetic-stone-duality} respectively. \ref{ODisc-quotient} follows from \Cref{overtly-discrete-colimit-finite}. For \ref{ODisc-choice}, note that any overtly discrete type is covered by a countable type, which enjoys dependent choice by Axiom 4 of \cite{synthetic-stone-duality}.
\end{proof}


\subsection{Scott continuity for Stone spaces}
\label{scott-continuity-for-cohomology}

Here we prove the results required for our cohomology computations, which are summed up as \Cref{eine-scott-continuity-stone}. It is a dependent version of the following statement: 

\begin{goal}[Non-dependent version]
Given a tower of Stone spaces $(S_k)_{k:\N}$ and a tower of overtly discrete types $(I_j)_{j:\N}$, we have that the canonical map $\mathrm{colim}_{k,j}(S_k\to I_j) \to (\mathrm{lim}_k S_k\to \mathrm{colim}_j I_j)$ is an equivalence.
\end{goal}

\begin{remark}
We call the above result and its generalisations Scott continuity. 
\end{remark}

First we deal with the case where $S_k$ is constant and the target is dependent. A key point is to show any map in $\Pi_{x:S}\, \mathrm{colim}_i\, I_i(x)$ with $S$ Stone and $I_i(x)$ overtly discrete factors through one of the $I_i$. To do this we will show it factors through $\mathrm{Im}(I_i)$ for some $i:\N$ and conclude from there. We start by an auxiliary lemma.

\begin{lemma}\label{overtly-discrete-union-open}
Given a tower of overtly discrete types $(I_i)_{i:\N}$, for any $i:\N$ we have that $\mathrm{Im}(I_i)\subseteq I$ is open. 
\end{lemma}

\begin{proof}
 For any $y:I$, we have that $y\in \mathrm{Im}(I_i)$ is by definition $\propTrunc{\Sigma_{x:I_i}\, x=_{I}y}$,
which is the propositional truncation of an overtly discrete type and therefore open.
\end{proof}

Now we show that factoring through the image is enough.

\begin{lemma}\label{factorisation-image-true-factorisation}
  Assume given a Stone space $S$ and for each $x:S$ a tower of overtly discrete types $(I_i(x))_{i:\N}$. 
  Then the canonical map $ \mathrm{colim}_j\Pi_{x:S} I_j(x) \to 
  \mathrm{colim}_i \Pi_{x:S} (\mathrm{Im} (I_i(x)))$ is surjective. 

\end{lemma}

\begin{proof}
  Assume $i:\N$ with $f:\Pi_{x:S}(\mathrm{Im}(I_i(x)))$. By local choice there exists a surjective map $p:T\to S$
with $g:\Pi_{x:T}\, I_i(p(x))$ such that $[g(x)] =_{I(p(x))} f(p(x))$ for all $x:T$.
Then we have
\[\forall(x,y:T).\, (p(x)=p(y) \to [g(x)] =_{I(p(x))} [g(y)])\]
so that
\[ \{x,y:T\ |\ p(x)=p(y)\} \to \exists(i:\N). [g(x)] =_{I_i(p(x))} [g(y)].\]
Since $\{x,y:T\ |\ p(x)=p(y)\}$ is Stone, we can apply \Cref{compact-hausforff-countable-cover} to get a $j:\N$ such that:
\[\forall(x,y:T).\, (p(x)=p(y) \to [g(x)] =_{I_j(p(x))} [g(y)])\]
which gives a factorisation of $f$ through $I_j$.
\end{proof}

From this, we can conclude our goal in the case where the source $S_k$ is constant in $k$. 
\begin{proposition}\label{scott-continuity-right}
Assume given a Stone space $S$ and for each $x:S$ a tower of overtly discrete types $(I_i(x))_{i:\N}$. Then the canonical map $\mathrm{colim}_i (\Pi_{x:S} I_i(x)) \to \Pi_{x:S} \mathrm{colim}_i I_i(x)$ is an equivalence.
\end{proposition}

\begin{proof}
First we check the canonical map is injective. Assume $f,g:\Pi_{x:S} I_i(x)$ such that
\[\forall(x:S).\, f(x) =_{I(x)} g(x).\]
We have that
\[\forall(x:S).\, \exists(j:\N).\, f(x) =_{I_j(x)} g(x)\]
so by \Cref{compact-hausforff-countable-cover} there exists a $k:\N$ such that
\[\forall(x:S).\, f(x) =_{I_k(x)} g(x).\]
This precisely means that $f=g$ in $\mathrm{colim}_i\, \Pi_{x:S} I_i(x)$. Note that this is sufficient to show injectivity. 

Now we check that the canonical map is surjective. Given a map $f: \Pi_{x:S}\, \mathrm{colim}_i\, I_i(x)$ we know that
\[\forall(x:S).\, \exists(i:\N).\, f(x)\in \mathrm{Im}(I_i(x)).\]
But by \Cref{overtly-discrete-union-open} we have that the proposition $f(x)\in \mathrm{Im}(I_i(x))$ is open, so by \Cref{compact-hausforff-countable-cover} there exists $j:\N$ such that:
\[\forall(x:S).\, f(x)\in \mathrm{Im}(I_j(x))\]
This precisely means that $f$ factors through $\mathrm{Im}(I_j)$. We conclude by \Cref{factorisation-image-true-factorisation}.
\end{proof}

Now we deal with the case where the target is constant and non-dependent. If the target is finite this follows from duality.

\begin{lemma}\label{factorisation-stone-finite}
Assume given a tower of Stone spaces $(S_k)_{k:\N}$ and a finite type $F$. Then the canonical map $\mathrm{colim}_k\,(S_k\to F)\to \left(\mathrm{lim}_k\,S_k\to F\right)$ is an equivalence.
\end{lemma}

\begin{proof}
Indeed we have that
\begin{eqnarray}
\mathrm{colim}_k\,(S_k\to F) &=& \mathrm{colim}_k\, \Hom(2^F, 2^{S_k})\nonumber\\
&=& \Hom(2^F, \mathrm{colim}_k\,2^{S_k})\nonumber\\
&=& \Spec(\mathrm{colim}_k\,2^{S_k})\to \Spec(2^F) \nonumber\\
&=& \mathrm{lim}_k\,S_k\to F\nonumber
\end{eqnarray}
where the second line comes from the fact that $2^F$ is finitely presented, and the other lines follow from Stone duality. We omit the verification that this is indeed the canonical map.
\end{proof}

Now we extend to the case where the target is a constant arbitrary overtly discrete type.

\begin{proposition}\label{scott-continuity-left}
Assume given a tower of Stone spaces $(S_k)_{k:\N}$ and an overtly discrete type $I$. Then the canonical map $\mathrm{colim}_k\,(S_k\to I)\to \left(\mathrm{lim}_k\,S_k\to I\right)$ is an equivalence.
\end{proposition}

\begin{proof}
There exists a tower of finite types $(I_i)_{i:\N}$ so that $I = \mathrm{colim}_i\,I_i$. By \Cref{scott-continuity-right} together with \Cref{factorisation-stone-finite} we have that
\begin{eqnarray}
\mathrm{colim}_k\,(S_k\to \mathrm{colim}_i\,I_i) &=& \mathrm{colim}_{k,i}\,(S_k\to I_i)\nonumber\\
&=& \mathrm{colim}_i\,(\mathrm{lim}_k\,S_k\to I_i)\nonumber\\
&=& \mathrm{lim}_k\,S_k\to \mathrm{colim}_i\,I_i.\nonumber
\end{eqnarray}
We omit the verification that this is indeed the canonical map.
\end{proof}

Now we prove the dual of Tychonov for Stone spaces, i.e.\ that a product of overtly discrete types indexed by a Stone space is itself overtly discrete. We need an auxiliary lemma.

\begin{lemma}\label{tychonov-dual-auxiliary}
Assume given a surjection between Stone spaces $p:T\to S$ and for each $x:S$ an overtly discrete type $I(x)$. If $\Pi_{x:T}I(p(x))$ is overtly discrete then so is $\Pi_{x:S}I(x)$.
\end{lemma}

\begin{proof}
Since the map is surjective we have an embedding $\Pi_{x:S}I(x)\subset \Pi_{x:T}I(p(x))$. But the fiber over $g:\Pi_{x:T}I(p(x))$ is
\[\forall (x,y:T).\, p(x)=p(y) \to g(x)=g(y)\]
which is open by \Cref{compact-hausdorff-compact}. Therefore $\Pi_{x:S}I(x)$ is an open subtype of an overtly discrete type, so it is itself overtly discrete.
\end{proof}

\begin{proposition}[Tychonov's Dual]\label{tychonov-dual-stone}
Assume given a Stone space $S$ and for each $x:S$ an overtly discrete type $I(x)$. Then $\Pi_{x:S}I(x)$ is overtly discrete.
\end{proposition}

\begin{proof}
By local choice and \Cref{tychonov-dual-auxiliary}, it is sufficient to show that the above holds if we assume given for each $x:S$ a tower of finite types $(\mathrm{Fin}(l_{k,x}))_{k:\N}$
such that for all $x:S$ we have that $I(x) = \mathrm{colim}_k\, \mathrm{Fin}(l_{k,x})$.
Then using \Cref{scott-continuity-right} and the fact that overtly discrete types are stable under sequential colimits, it is enough to prove that $\Pi_{x:S} \mathrm{Fin}(l_{k,x})$ is overtly discrete for any $k:\mathbb N$. 

Using boundedness there exists some $n:\N$ such that $\Pi_{x:S} \mathrm{Fin}(l_{k,x}) = \Pi_{i<n}(S_i\to \mathrm{Fin}(i))$ where $S_i = \{x:S\ |\ l_{k,x} = i\}$. Then by \Cref{factorisation-stone-finite} we know that each $S_i\to \mathrm{Fin}(i)$ is overtly discrete, and we conclude using the fact that overtly discrete types are closed under finite products.
\end{proof}

So far we have two versions of Scott continuity (Propositions \ref{scott-continuity-right} and \ref{scott-continuity-left}), neither clearly implying the other. In the rest of this section we will prove a common generalisation suggested to us by Reid Barton. We start by an auxiliary definition.

\begin{definition}\label{category-scott-continuity}
We have a category ${\mathcal C}_\Stone$ defined by:

\begin{itemize}
\item An object consists of $S:\Stone$ and $I:S\to \ODisc$.
\item A morphism from $(S,I)$ to $(T,J)$ consists of $p:T\to S$ with $q:\Pi_{x:T}(I(p(x))\to J(x))$.
\end{itemize}
\end{definition}

The arrows are defined such that we have a covariant functor $\Pi:{\mathcal C}_\Stone\to \ODisc$. It is indeed valued in $\ODisc$ by \Cref{tychonov-dual-stone}. Now we prove the general version of Scott continuity for Stone spaces.

\begin{theorem}[Scott continuity for Stone spaces]\label{eine-scott-continuity-stone}
The functor $\Pi : {\mathcal C}_\Stone \to \ODisc$ commutes with sequential colimits.
\end{theorem}

\begin{proof}
  We assume given a tower in ${\mathcal C}_\Stone$.  This means we have a tower of Stone spaces $(S_k)_{k:\N}$, 
 with for all $k:\N$ a dependent type $I_k:S_k\to \ODisc$, 
and maps $\Pi_{x:S_{k}}\big(I_i(x_i)\to I_{k}(x)\big).$
We want to prove that the canonical map $\mathrm{colim}_i\, (\Pi_{x:S_i}I_i(x)) \to \Pi_{x:\mathrm{lim}_kS_k}\mathrm{colim}_i\, I_i(x_i)$ is an equivalence. 

By general reasoning on colimits and Propositions \ref{scott-continuity-right} and \ref{scott-continuity-left}, we get
\begin{eqnarray}
\mathrm{colim}_i\, (\Pi_{x:S_i}\,I_i(x)) &=& \mathrm{colim}_{i,k\geq i}\, \Pi_{x:S_k}\, I_i(x_i)\nonumber\\
&=& \mathrm{colim}_{i,k\geq i}\, \Pi_{x:S_i}\,\Pi_{y:S_k} (y_i=x)\to I_i(x) \nonumber\\
&=& \mathrm{colim}_i\,\Pi_{x:S_i} \mathrm{colim}_{k\geq i}\, \Pi_{y:S_k} (y_i=x)\to I_i(x)\nonumber\\
&=& \mathrm{colim}_i\,\Pi_{x:S_i} \mathrm{colim}_{k\geq i}\, (\{y:S_k\ |\ y_i=x\} \to I_i(x))\nonumber\\
&=& \mathrm{colim}_i\,\Pi_{x:S_i} (\mathrm{lim}_{k\geq i}\, \{y:S_k\ |\ y_i=x\}) \to I_i(x)\nonumber\\
&=& \mathrm{colim}_i\,\Pi_{y:\mathrm{lim}_{k}S_k}\, I_i(y_i)\nonumber\\
&=& \Pi_{y:\mathrm{lim}_{k}S_k}\, \mathrm{colim}_i\, I_i(y_i).\nonumber
\end{eqnarray}
We omit the verification that this is indeed the canonical map.
\end{proof}

\subsection{Barton-Commelin's condensed type theory axioms}
\label{barton-commelin}

We have already proven all the results needed for our cohomology computations. In this section we complete the proof that Barton-Commelin's condensed type theory axioms hold in synthetic Stone duality. These axioms postulate two classes of types (called $\CHaus$ and $\ODisc$) such that:
\begin{itemize}
\item Both classes are closed under identity types, $\Sigma$-types and quotients. 
\item $\Chaus$ is closed under sequential limits and $\ODisc$ under sequential colimits.
\item Both classes satisfy local choice.
\item The classes interact well in the sense that they satisfy Tychonov, its dual and Scott continuity.
\end{itemize}

We have already defined the class of overtly discrete types and proved its required closure properties in \Cref{overtly-discrete-closure}. We have shown that Stone spaces enjoy the required interaction results with overtly discrete types in \Cref{scott-continuity-for-cohomology}. But they are not closed under quotient. The solution is to define compact Hausdorff spaces as quotients of Stone spaces by closed equivalence relations, and then extend the interaction results from Stone spaces to compact Hausdorff spaces.

\begin{definition}
A type $C$ is a compact Hausdorff space if its identity types are closed and there exists a Stone space $S$ with a surjection $S\to C$.
\end{definition}

To prove that compact Hausdorff spaces are closed under sequential limits, we need the following auxiliary lemma.

\begin{lemma}\label{sequential-limit-Hausdorff}
Assume given a tower of compact Hausdorff spaces $(C_k)_{k:\N}$. There exists a tower of Stone spaces $(S_k)_{k:\N}$ with a map of towers $(S_k\to C_k)_{k:\N}$ which is level-wise surjective, such that the induced map $\mathrm{lim}_k\,S_k\to \mathrm{lim}_k\,C_k$ is also surjective.



\end{lemma}

\begin{proof}
We will build a tower of Stone spaces $(S_k)_{k:\N}$ and a map of towers $(p_k:S_k\to C_k)_{k:\N}$ such that the induced maps $S_{k+1}\to C_{k+1}\times_{C_k}S_k$ are surjective, which immediately implies $p_k$ level-wise surjective by induction on $k$, and implies the induced map $\mathrm{lim}_k\,S_k\to \mathrm{lim}_k\,C_k$ surjective by dependent choice.

For $k=0$, by definition there exists a Stone space $S_0$ with a surjection $p_0:S_0\to C_0$. 

Next assume a surjection $p_k:S_k\to C_k$. We shall show there merely exists a Stone space $S_{k+1}$ with a map $p_{k+1}:S_{k+1}\to C_{k+1}$ making the appropriate square commute, such that the induced map $S_{k+1}\to C_{k+1}\times_{C_k} S_k$ is a surjection (and therefore $p_{k+1}$ is a surjection).

By definition, there exists a Stone space $T$ with a surjection $q:T \to C_{k+1}$. Then we define $S_{k+1}$ such that the following squares are pullback:
\begin{center}
\begin{tikzcd}
S_{k+1}\ar[d,swap,"\pi_1"]\ar[r] & C_{k+1}\times_{C_k} S_k\ar[r]  \ar[d]& S_k\ar[d,"p_k"]\\
T \ar[r,swap,"q"] & C_{k+1}\ar[r]  & C_k
\end{tikzcd}
\end{center}
Note that $S_{k+1}$ is Stone by \Cref{Stone-closure} and identity types in $C_{k+1}$ being closed.
We define $p_{k+1} = q\circ \pi_1$. The induced map in $S_{k+1}\to C_{k+1}\times_{C_k} S_k$ is a surjection as it is a pullback of the surjection $q$. 

By dependent choice we get the required map of towers and surjectivity of the induced map $\lim_kS_k \to \lim_kC_k$. 
\end{proof}

We are now ready to prove the required closure properties for compact Hausdorff spaces:

\begin{proposition}
We have the following:

\begin{enumerate}[(i)]
  \item\label{CHaus-finite} Finite types are compact Hausdorff spaces.
  \item\label{CHaus-id-sigma} Compact Hausdorff spaces are stable under identity types and $\Sigma$-types.
  \item\label{CHaus-quotient} Compact Hausdorff spaces are stable under quotients by closed equivalence relations.
  \item\label{CHaus-seqlim} Compact Hausdorff spaces are stable under sequential limits.
  \item\label{CHaus-choice} Compact Hausdorff spaces have local choice.
\end{enumerate}
\end{proposition}

\begin{proof}
  Note that all Stone types are compact Hausdorff, and identity types of compact Hausdorff types are Stone. Thus \ref{CHaus-finite}, \ref{CHaus-quotient}, \ref{CHaus-choice} and closure under identity types follow from \Cref{Stone-closure}. \ref{CHaus-id-sigma} then follows from Lemma 4.11 of \cite{synthetic-stone-duality}. For \ref{CHaus-seqlim}, 
assume given a tower of compact Hausdorff spaces $(C_k)_{k:\N}$. Closed propositions are stable under sequential limits, so identity types in $\mathrm{lim}_k\,C_k$ are closed. By \Cref{sequential-limit-Hausdorff} we get a surjection from a Stone space to $\mathrm{lim}_k\,C_k$.
\end{proof}


Next we need to prove Tychonov and its dual for compact Hausdorff spaces. Note we did not prove Tychonov for Stone spaces as it was never needed in our development, although the same proof would work.

\begin{proposition}[Tychonov]
Assume given an overtly discrete type $I$ and for each $i:I$ a compact Hausdorff space $C(i)$. Then $\Pi_{i:I}\,C(i)$ is a compact Hausdorff space.
\end{proposition}

\begin{proof}
We can assume $I = \mathrm{colim}_{k:\N}\,I_k$ with $I_k$ finite. Then $\Pi_{i:I}\,C(i) = \lim_{k:\N}\, \Pi_{j:I_k}\,C([j])$
and we can conclude using that compact Hausdorff spaces are stable under sequential limits and finite products.
\end{proof}

Extending the Tychonov's dual from Stone spaces to compact Hausdorff spaces only requires generic reasoning on quotients.

\begin{proposition}[Tychonov's dual]
Assume given a compact Hausdorff space $C$ and for each $x:C$ an overtly discrete type $I(x)$. Then $\Pi_{x:C}\,I(x)$ is an overtly discrete type.
\end{proposition}

\begin{proof}
We consider a surjection $p:S\to C$ with $S$ Stone. Then
\[\Pi_{x:C}\,I(x) = \{f:\Pi_{x:S}\,I(p(x))\ |\ \forall(x,y:S).(p(x)=p(y)\to f(x)=f(y))\}.\]
But $\forall(x,y:S).(p(x)=p(y)\to f(x)=f(y))$ is open by \Cref{compact-hausdorff-compact} and $\Pi_{x:S}\,I(p(x))$ is overtly discrete by \Cref{tychonov-dual-stone}, so we can conclude.
\end{proof}

Finally we extend Scott continuity to compact Hausdorff spaces. We write ${\mathcal C}_\CHaus$ for ${\mathcal C}_\Stone$ as given in \Cref{category-scott-continuity} with Stone spaces replaced by compact Hausdorff spaces. 

\begin{theorem}[Scott Continuity]\label{scott-continuity-chaus}
The functor $\Pi : {\mathcal C}_\CHaus \to \ODisc$ commutes with sequential colimits.
\end{theorem}

\begin{proof}
Assume given a tower in ${\mathcal C}_\Chaus$ denoted by $(C_i,I_i)_{i:\N}$. By \Cref{sequential-limit-Hausdorff} we can consider a tower of Stone spaces $(S_i)_{i:\N}$ with a level-wise surjection $(p_i:S_i\to C_i)_{i:\N}$ to the tower $(C_i)_{i:\N}$.
Then the canonical map
\[\mathrm{colim}_i(\Pi_{x:C_i}\,I_i(x) ) \to \Pi_{x:C}\,I(x)\]
is equal to the canonical map
\[ \left\{ [f_i] : \mathrm{colim}_i\, \Pi_{x:S_i}\, I_i(p_i(x))\ |\ \mathrm{colim}_{j\geq i}\, Q_j(f_i)\right\} \longrightarrow \left\{f:\Pi_{x:S}\, I(p(x))\ |\ Q(f)\right\} \]
where we pattern-matched on the terms of the colimit and defined
\begin{eqnarray}
  Q_j(f_i) &=& \forall(x,y:S_j).\, p_j(x)=p_j(y)\to [f_i(x_i)]=_{I_j}[f_i(y_i)]\nonumber\\
Q(f) &=& \forall(x,y:S).\, p(x)=p(y)\to f(x)=f(y).\nonumber
\end{eqnarray}
Then by \Cref{eine-scott-continuity-stone} we have that the canonical map
\[\epsilon : \mathrm{colim}_i(\Pi_{x:S_i}\,I_i(p_i(x))) \to \Pi_{x:S}\, I(p(x))\]
is an equivalence, and by \Cref{eine-scott-continuity-stone} again we have that the canonical map
\[\mathrm{colim}_{j\geq i}\,Q_j(f_i) \to Q(\epsilon[f_i])\]
is an equivalence as well so we can conclude.
\end{proof}

\section{Cohomology}
In this section, we leverage Scott continuity to compute cohomology for Stone spaces and compact Hausdorff spaces. In \Cref{first-cohomology-stone-chaus} we study the first cohomology groups with (not necessarily abelian) overtly discrete coefficients. We show they vanish for Stone spaces, and explain how they can be computed for a compact Hausdorff space using cocycles. In \Cref{vanishing-stone} and \Cref{cech-sheaf-agree-section} we extend these results to higher cohomology groups. These results are used in \Cref{interval-acyclic} to prove that the interval is acyclic in the sense that its cohomology with overtly discrete coefficient vanish (\Cref{cohomology-I}). Recall that by \Cref{overtly-discrete-countably-presented}, overtly discrete coefficients are the same as countably presented coefficients. This section extends \cite[Section 5]{synthetic-stone-duality}, where the results were proved for the first integral cohomology groups.

\begin{remark}\label{familiarWithCohomology}
  We will assume familiarity with cohomology in homotopy type theory. We now give a quick reminder. Given a type $X$ with for each $x:X$ a group $G(x)$, the cohomology group $H^n(X,G)$ is defined as $\|\Pi_{x:X} \K(G(x),n)\|_0$. 
  Here $\K(G,n)$ refers to the $n$'th-delooping of the group $G$, which is the unique $n-1$-connected pointed $n$-type whose $n$'th loop space is $G$. Such a delooping exists for any group if $n=1$, and for abelian groups if $n\geq 1$. 
  The first delooping $\K(G,1)$ is equivalent to the type $\B G$ of $G$-torsors, and given $\alpha:\B G$, we silently identify $\alpha$ with $\alpha = 0$ where $0$ is the trivial torsor, as giving a point in a torsor is the same as proving the torsor is trivial. 
  More on the cohomology can be found in \cite{evan-master-thesis}. Other helpful references include \cite{hott, warn2024, Sym, LicataFinster}.
\end{remark}

\subsection{Non-abelian cohomology for Stone spaces and compact Hausdorff spaces}
\label{first-cohomology-stone-chaus}

In this section we will show the vanishing of the non-abelian cohomology groups of Stone spaces with overtly discrete coefficients, and explain how to compute these cohomology groups for compact Hausdorff spaces. Our main tool will be non-abelian \v{C}ech cohomology, which we now introduce.

\begin{definition}\label{dfnCocycle}
Assume given a type $X$  and for each $x:X$ an inhabited type $Y(x)$ and a group $G(x)$.
\begin{itemize}
\item A cocycle is a $\delta:\Pi_{x:X}\,G(x)^{Y(x)^2}$ such that for all $x:X$ and $y_0,y_1,y_2:Y(x)$ we have $\delta_x(y_0,y_1)\cdot \delta_x(y_1,y_2) = \delta_x(y_0,y_2)$.
\item Two cocycles $\delta$ and $\delta'$ are called cohomologous if there exists $\gamma:\Pi_{x:X}\,G(x)^{Y(x)}$ such that for all $x:X$ and $y_0,y_1:Y(x)$ we have $\gamma_x(y_0)\cdot\delta_x(y_0,y_1) = \delta'_x(y_0,y_1)\cdot\gamma_x(y_1)$.
\end{itemize}
\end{definition}

\begin{definition}\label{dfnCechCohomology}
Assume given a type $X$  and for each $x:X$ an inhabited type $Y(x)$ and a group $G(x)$. 
\begin{itemize}
\item We define the non-abelian \v{C}ech cohomology $\check{H}^1(X,Y,G)$ as the quotient of cocycles by being cohomologous.
\item We define $H^1(X,Y,G)$ as $\{\alpha:H^1(X,G)\ |\ \pi^*(\alpha) = 0\}$ where $\pi$ is the projection $\Sigma_{x:X}\,Y(x)\to X$.
\end{itemize}
\end{definition}

\begin{remark}
We call this cohomology \v{C}ech due to its use of cocycles, despite the map $\Sigma_XY\to X$ being any surjection rather than specifically an open cover. We will apply it when $\Sigma_XY$ is Stone and $X$ is compact Hausdorff. In this situation it is more akin to condensed cohomology from \cite{Condensed} than to \v{C}ech cohomology.
\end{remark}

\begin{lemma}\label{CechConditionEquivalentStatement}
  Let $X,Y,G,\pi$ be as above. For $\alpha : H^1(X,G)$, we have $\pi^*(\alpha) = 0$ if and only if there exists some $\beta:\Pi_{x:X}\alpha_x^{Y(x)}$. 
\end{lemma}
\begin{proof}
  Let $\alpha: \Pi_{x:X} \B G(x)$. Then $\alpha \circ \pi : \Pi_{(x,y):\Sigma_XY} \B G(x)$ equals $0$ iff for all $x:X, y:Y(x)$ we have $\alpha_x = 0$. In $\B G$, we identify $\alpha_x =0$ and $\alpha_x$. 
\end{proof}
The following result justifies the interest of this non-abelian \v{C}ech cohomology. The proof can be found as \Cref{non-abelian-chech-is-sheaf-generic} in \Cref{non-abelian-cech}. We did not include it in the core text as it is quite technical and works in plain HoTT, making it not so relevant to synthetic Stone duality, and of independent interest to homotopy type theorists.

\begin{proposition}
Assume given a type $X$ and for each $x:X$ an inhabited type $Y(x)$ and a group $G(x)$. Then $H^1(X,Y,G)=\check{H}^1(X,Y,G)$.
\end{proposition}

Now we are ready to work with Stone spaces and overtly discrete coefficients. First we extend Scott continuity from maps to \v{C}ech cohomology groups.


\begin{lemma}\label{first-cech-scott-continuity}
Assume given a Stone space $S$ and for each $x:S$ a tower of inhabited Stone spaces $(T_k(x))_{k:\N}$ with an overtly discrete group $G(x)$. 
Then $\check{H}^1(S,T,G) = \mathrm{colim}_k\, \check{H}^1(S,T_k,G)$.
\end{lemma}

\begin{proof}
We use \Cref{eine-scott-continuity-stone} to prove that the type of cocyles for $(S,T,G)$ is the sequential colimit of the types of cocycles for $(S,T_k,G)$, together with the analog result for coboundaries. We conclude using that quotienting commutes with sequential colimits. We omit the details.
\end{proof}


Now we will show that the first \v Cech cohomology groups vanish for Stone spaces.

\begin{lemma}\label{cech-vanishing-first-stone}
Assume given a Stone space $S$ and for each $x:S$ an inhabited Stone space $T(x)$ with an overtly discrete group $G(x)$. Then $\check{H}^1(S,T,G) = 0$.
\end{lemma}

\begin{proof}
  By \Cref{finite-approximation-stone-surjection-cohomology}, we get for each $x:S$ a tower of Stone spaces $(T_k(x))_{k:\N}$ such that $\mathrm{lim}_k\,T_k(x) = T(x)$ and we merely have $\Pi_{x:S}\,T_k(x)$ for all $k:\N$. By \Cref{first-cech-has-section-vanish} it follows that $\check{H}^1(S,T_k,G) = 0$ for all $k:\N$ so we can conclude by \Cref{first-cech-scott-continuity}.
\end{proof}

Now we conclude the vanishing of the usual cohomology groups for Stone spaces. 

\begin{proposition}\label{vanishing-first-stone}
Assume given a Stone space $S$ and for each $x:S$ an overtly discrete group $G(x)$. Then $H^1(S,G) = 0$.
\end{proposition}

\begin{proof}
  Let us consider $\alpha:H^1(S,G)$. By local choice there is a family $T(x)$ of inhabited Stone spaces depending on $x:S$ with $\|\Pi_{x:S}\Pi_{t:T(x)}\, \alpha = 0 \|$, so $\alpha$ is in $H^1(S,T,G)$. But by \Cref{non-abelian-chech-is-sheaf-generic} we have $H^1(S,T,G) = \check{H}^1(S,T,G)$ and by \Cref{cech-vanishing-first-stone} we have $\check{H}^1(S,T,G) = 0$, so that $\alpha=0$.
\end{proof}

Finally, we conclude that \v{C}ech cohomology agrees with usual cohomology for compact Hausdorff spaces.

\begin{proposition}\label{non-abelian-cech-and-sheaf-agree}
Assume given a compact Hausdorff space $X$, a surjection $S\twoheadrightarrow X$ with $S$ Stone and for each $x:X$ an overtly discrete group $G(x)$. Then $H^1(X,G) = \check{H}^1(X,S,G)$.
\end{proposition}

\begin{proof}
From \Cref{vanishing-first-stone} and \Cref{non-abelian-chech-is-sheaf-generic-ayclic-cover}.
\end{proof}

\subsection{Vanishing of higher cohomology for Stone spaces}
\label{vanishing-stone}

The goal of this section is to extend \Cref{vanishing-first-stone} to higher cohomology groups. We proceed by induction on the cohomology index, which requires strengthening the result to deloopings of overtly discrete abelian groups commuting with Stone-indexed $\Pi$-types. First we present some preliminary results and definitions that work in plain HoTT.

\begin{definition}
  Assume given $n:\N$ and a type $S$ with for each $x:S$ an abelian group $A(x)$. We write $\epsilon_n^{S,A}$ for the canonical map from $\K(\Pi_{x:S}A(x),n)$ to $\Pi_{x:S}\,\K(A(x),n)$.
\end{definition}

Our goal is then to show that $\epsilon_n^{S,A}$ is an equivalence when $S$ is Stone and each $A(x)$ is overtly discrete. 

\begin{lemma}\label{ev-eq-acyclic}
  Assume given $n\geq 1$ and a type $S$ with for each $x:S$ an abelian group $A(x)$. If $\epsilon_n^{S,A}$ is an equivalence, then $H^n(S,A) = 0$. 
\end{lemma}

\begin{proof}
  If $\epsilon_n^{S,A}$ is an equivalence then
  $H^n(S,A) = \propTrunc{\Pi_{x : S}\, \K(A(x),n)}_0 = \propTrunc{\K(\Pi_{x : S} A(x) , n)}_0$
  which is contractible because $n\geq 1$. 
\end{proof}

\begin{lemma}\label{ev-embedding}
  Assume given $n:\N$ and a type $S$ with for each $x:S$ an abelian group $A(x)$. If $\epsilon_n^{S,A}$ is an equivalence, then $\epsilon_{n+1}^{S,A}$ is an embedding. 
\end{lemma}

\begin{proof}
  The source is pointed and connected, so it is enough to prove the induced map
  \[\Omega(\K(\Pi_{x:S}A(x),n+1)) \to \Omega(\Pi_{x:S}\, \K(A(x),n+1))\]
  is an equivalence, where $\Omega$ denotes the loop space. But this map is equal to the canonical map
  \[\epsilon_n^{S,A} : \K(\Pi_{x:S}A(x),n) \to \Pi_{x:S}\,\K(A(x),n)\]
  which is assumed to be an equivalence.
\end{proof} 

\begin{lemma}\label{acyclic-ev-surjective}
  Assume given $n\geq 1$ and a type $S$ with for each $x:S$ an abelian group $A(x)$. If $H^n(S,A) = 0$, then $\epsilon_{n}^{S,A}$ is a surjection.
\end{lemma}

\begin{proof}
  Since $\K(\Pi_{x:S}A(x),n)$ is inhabited, it is enough to show that $\Pi_{x : S}\, \K(A_x,n)$ is $0$-connected, 
  which exactly means that $H^{n}(S,A)=0$. 
\end{proof} 

Now we are ready to prove the desired result.



\begin{theorem}\label{eilenberg-exponentials}
Assume given $n:\N$ and a Stone space $S$ with for each $x:S$ an overtly discrete abelian group $A(x)$. Then the map $\epsilon_n^{S,A}$ is an equivalence.
\end{theorem}

\begin{proof}
  We proceed by induction on $n$. For $n=0$ it is clear.
  
  Now assume the result holds for some $n:\N$.
  
  By this induction hypothesis and \Cref{ev-embedding}, we have that $\epsilon_{n+1}^{S,A}$ is an embedding. We just need to prove that it is surjective to conclude, and by \Cref{acyclic-ev-surjective}, it's sufficient to show that $H^{n+1}(S,A) = 0$. For $n=0$ this is the abelian version of \Cref{vanishing-first-stone}. 
  
  Now we assume $n\geq 1$. Assume given $\alpha:H^{n+1}(S,A)$, by local choice and \Cref{CechConditionEquivalentStatement} there exists a family of inhabited Stone spaces $(T(x))_{x:S}$ such that $\pi^*(\alpha) : H^{n+1}(\Sigma_{x:S}T(x), A\circ\pi)$ is $0$, where $\pi:\Sigma_{x:S}\,T(x)\to S$ is the first projection. Consider the factorisation of $\pi^*$ as
  \[ H^{n+1}(S,A)\to H^{n+1}(S,\lambda x.A(x)^{T(x)}) \to H^{n+1}(\Sigma_{x:S}T(x), A\circ\pi). \]
  We will show that both maps are injective, which will imply $\alpha=0$.

\begin{itemize}
 \item For each $x:S$ we define an abelian group $L(x)$ by the exact sequence
  \[  0\to A(x) \to A(x)^{T(x)} \to L(x) \to 0. \]
The long exact cohomology sequence then gives exactness of
\[ H^n(S,L)\to H^{n+1}(S,A)\to H^{n+1}(S,\lambda x. A(x)^{T(x)}).\]
By \Cref{tychonov-dual-stone} we get that $L(x)$ is a quotient of overtly discrete groups, and therefore overtly discrete. So by the induction hypothesis and \Cref{ev-eq-acyclic} we have that $H^n(S,L)=0$. Then the first map in the factorisation is indeed injective.
\item By the induction hypothesis and \Cref{ev-embedding}, for all $x:S$ the map $\epsilon_{n+1}^{T(x),A(x)}$ is an embedding. So the second map in the factorisation is indeed injective. 
\end{itemize}
\end{proof}

\begin{corollary}\label{vanishing-cohomology-stone}
Assume given $n\geq 1$ and a Stone space $S$ with for each $x:S$ an overtly discrete abelian group $A(x)$. Then $H^n(S,A) = 0$.
\end{corollary}

\subsection{\v{C}ech cohomology for compact Hausdorff spaces}
\label{cech-sheaf-agree-section}

\begin{definition}\label{dfnCech}
Assume given a type $X$ with for each $x:X$ an inhabited type $Y(x)$ and an abelian group $A(x)$. We define its \v{C}ech complex $\check{C}(X,Y,A)$ as
\[\Pi_{x:X}A(x)^{Y(x)} \overset{\delta_1}{\longrightarrow} \Pi_{x:X}A(x)^{Y(x)^2} \overset{\delta_2}{\longrightarrow} \Pi_{x:X}A(x)^{Y(x)^3} \overset{\delta_3}{\longrightarrow} \cdots \]
with
\[\delta_n(\alpha)_x(y_0,\cdots,y_n) = \Sigma_{i=0}^n (-1)^i \alpha_x(y_0,\hdots,\hat{y_i},\hdots,y_n)\]
We have that $\delta_{n+1} \circ \delta_n = 0$.
We define the $n$-th \v{C}ech cohomology group $\check{H}^n(X,Y,A)$ as the $n$-th cohomology group of this chain complex.
\end{definition}

In \Cref{abelian-higher-cech}, we prove some technical results about \v Cech cohomology, which are valid in plain HoTT. For the purpose of synthetic Stone duality our main result is the following:

\begin{theorem}\label{cech-and-sheaf-agree}
  Assume given a compact Hausdorff space $X$ and a surjection $q:S \twoheadrightarrow X$ with $S$ Stone, with for each $x:X$ an overtly discrete abelian group $A(x)$. Then there is a natural isomorphism $H^n(X,A) = \check H^n(X,S,A)$. 
\end{theorem}

\begin{proof}
  We use the identification $S(x) = q^{-1}(x)$, which was already implicit in the statement. We proceed by induction on $n$. The base case is given by \Cref{ZeroCohomologyAgree}. Suppose now that we have natural isomorphisms $H^n(X,B) = \check H^n(X,S,B)$ for all families of overtly discrete abelian groups $B(x)$ depending on $x:X$. In particular by \Cref{tychonov-dual-stone} and \Cref{overtly-discrete-closure}, the cohomologies agree for $B(x) = A(x)^{S(x)}/A(x)=:L(x)$ and for $B(x) = A(x)^{S(x)}=:E(x)$. 
  Now by \Cref{eilenberg-exponentials} we get that $S$ is a \v{C}ech cover for $X,A$ in the sense of \Cref{cech-cover-abstract}, so we can apply \Cref{inductive-definition-cohomology-general} and \Cref{inductive-definition-cech-cohomology-general} to get the following exact sequences
  \begin{align*}
    H^{n}(X,E) \to &H^{n}(X,L)\to H^{n+1}(X,A)\to 0\\
    \check{H}^{n}(X,S,E) \to &\check{H}^{n}(X,S,L)\to \check{H}^{n+1}(X,S,A)\to 0.
  \end{align*}
  From the induction hypothesis we conclude there is an isomorphism $H^{n+1}(X,A) = \check H^{n+1}(X,S,A)$. The isomorphism is natural because the exact sequences are natural.
\end{proof}

\subsection{The unit interval is acyclic}
\label{interval-acyclic}

Recall from \parencite[Section 4.4]{synthetic-stone-duality} that the interval $\I = [0,1]$ can be defined using Cauchy or Dedekind reals. For each $n:\N$, we can define $cs_n: 2^n \to \I$ by $cs_n(\alpha) = \sum\limits_{i<n} \frac{\alpha(i)}{2^{i+1}}$, and then we can define $cs: 2^\N \to \I$ by $cs(\alpha) = \lim\limits_{n\to\infty} cs_n(\alpha|_n)$. This map is surjective.

In this section we will show that the interval is acyclic in the sense that its higher cohomology with overtly discrete coefficient vanish. First we show that the interval is connected.

\begin{lemma}\label{interval-connected}
Given $I$ a finite type, any map from $\I$ to $I$ is constant.
\end{lemma}

\begin{proof}
We consider the map $p : 2^\N\to\I\to I$, by \Cref{factorisation-stone-finite} it factors through $2^n$ for some $n:\N$. 

Let us prove that for all $k:\N$, if the map factors through $2^{k+1}$ as $p_{k+1}$ then it factors through $2^k$. Consider $\alpha:2^k$, then since $p$ factors through $\I$, we have that $p(\alpha,1,0,0,\hdots) = p(\alpha,0,1,1,\hdots)$ so that $p_{k+1}(\alpha,0) = p_{k+1}(\alpha,1)$, and $p_{k+1}$ indeed factors through $2^k$, therefore so does $p$.

From this we get that $p$ factors through $2^0$, so it is indeed constant.
\end{proof}

The following definition allows us to approximate the fibers of $cs$ by finite objects.

\begin{definition}\label{description-Cn-simn}
  Define $\mathbb I_n^{\sim k}$ to be 
  the type of $k+1$-tuples of binary sequences in $2^n$ such that for any $a,b:2^n$ in the tuple, we have 
  $|cs_n (a) -cs_n(b) |\leq\frac1{2^n}$. 
  Note that at most two distinct such sequences occur in a tuple, that 
  $\mathbb I_n^{\sim k}$ is finite, and that
  $$\Sigma_{x : \mathbb I} (cs^{-1}(x))^{k+1} = \lim_{n} \mathbb I_n^{\sim k}.$$
\end{definition}

The relevant combinatorial properties of these approximations are presented in \Cref{combinatorialIntervalSection}.
We will now use them to prove that the interval is acyclic. 

\begin{theorem}\label{cohomology-I}
The unit interval is acyclic, in the sense that:

\begin{enumerate}[(i)]
\item Given $I$ an overtly discrete type, any map in $\I\to I$ is constant.
\item Given $G$ an overtly discrete group, we have that $H^1(\I,G) = 0$.
\item Given $A$ an overtly discrete abelian group, we have that $H^n(\I,A) = 0$ for all $n\geq 1$.
\end{enumerate}
\end{theorem}

\begin{proof}
We prove each point as follows:

\begin{enumerate}[(i)]
\item Given a map $p:\I\to I$, we write $I=\mathrm{colim}_jI_j$ with $I_j$ finite. By \Cref{scott-continuity-chaus} we know that $p$ factors through $I_k$ for some $k$, but by \Cref{interval-connected} any map from $\I$ to $I_k$ is constant so $p$ is indeed constant.
\item Consider $cs:2^\N\to\I$ and the associated \v{C}ech cover $T$ of $\I$ defined by: 
\[T(x) = cs^{-1}(x))\]
Then we have that $\mathrm{lim}_n\I_n^{\sim l} = \Sigma_{x:\I} T(x)^l$. 
By \Cref{LemmaExactnessIntervalApproxFirstTerms} and stability of exactness under sequential colimit, we have an exact sequences:
\[ \mathrm{colim}_n G^{\I_n} \to \mathrm{colim}_n G^{\I_n^{\sim1}}\to \mathrm{colim}_n G^{\I_n^{\sim2}}\]
By \Cref{scott-continuity-left} this sequence is equivalent to
\[\Pi_{x:\I}G^{T(x)} \to  \Pi_{x:\mathbb{I}}G^{T(x)^2} \to  \Pi_{x:\mathbb{I}}G^{T(x)^3}\]
The exactness then implies that $\check{H}^1(\I,T,G) = 0$.
We conclude by \Cref{non-abelian-cech-and-sheaf-agree}.
\item Same as point (ii) using \Cref{cech-and-sheaf-agree} instead of \ref{non-abelian-cech-and-sheaf-agree} and \Cref{LemmaExactnessIntervalApproxLaterTerms} in addition to \ref{LemmaExactnessIntervalApproxFirstTerms}. 
\end{enumerate}

\end{proof}

This acyclicity result can be used to prove that some types $X$ are $\I$-local, i.e.\ that the canonical map $X\to X^\I$ is an equivalence.

\begin{lemma}\label{delooping-I-local}
We have the following:

\begin{enumerate}[(i)]
\item Any overtly discrete type is $\I$-local.
\item Given $G$ an overtly discrete group, we have that $\B G$ is $\I$-local.
\item Given $A$ an overtly discrete abelian group and $n:\N$, we have that $\K(A,n)$ is $\I$-local.
\end{enumerate}
\end{lemma}

\begin{proof}
As follows:

\begin{enumerate}[(i)]
\item From \Cref{cohomology-I}(i).
\item Identity types in $\B G$ are $G$-torsors, therefore they are $\I$-local by (i), so the map $\B G\to (\B G)^\I$ is an embedding. It is surjective by \Cref{cohomology-I}(ii).
\item By induction on $n:\N$, the case $n=0$ is point (i). Assume it holds for $n\geq 0$, then identity types in $\K(A,n+1)$ are $\K(A,n)$-torsors, therefore they are $\I$-local by the induction hypothesis, so the map $\K(A,n+1)\to \K(A,n+1)^\I$ is an embedding. It is surjective by \Cref{cohomology-I}(iii).
\end{enumerate} 
\end{proof}

\begin{proposition}\label{postnikov-I-local}
Assume given $X$ a type such that:

\begin{itemize}
\item $X$ is Postnikov complete (i.e.\ $\mathrm{lim}_k\propTrunc{X}_k = X$).
\item $\propTrunc{X}_0$ is overtly discrete.
\item For all $x:X$ and $n\geq 1$, we have that $\pi_n(X,x)$ is overtly discrete.
\end{itemize}
Then $X$ is $\I$-local.
\end{proposition}

\begin{proof}
By Postnikov completion it is enough to prove that $\propTrunc{X}_n$ is $\I$-local for all $n:\N$. We proceed by induction on $n:\N$. 

For $n=0$ this is \Cref{delooping-I-local}(i).

For $n=1$ we consider the map $\propTrunc{X}_1\to \propTrunc{X}_0$. From the $n=0$ case we just need to prove its fibers are $\I$-local, but they merely are of the form $\B\pi_1(X,x)$ for some $x:X$, so we conclude by \Cref{delooping-I-local}(ii). 

Assuming this holds for $n\geq 1$, we have a map $\propTrunc{X}_{n+1}\to \propTrunc{X}_n$. By the induction hypothesis we just need to prove its fibers are $\I$-local to conclude that $\propTrunc{X}_{n+1}$ is $\I$-local. But the fibers are merely of the form $\K(\pi_{n+1}(X,x),n+1)$ for some $x:X$, so we conclude by \Cref{delooping-I-local}(iii). 
\end{proof}

\appendix
\section{Non-abelian \v{C}ech cohomology}\label{app-non-abelian-cech}
\label{non-abelian-cech}


In this section we work in plain HoTT and study non-abelian torsors over an arbitrary type $X$. Our goal is to describe non-abelian torsors over $X$ trivialised by a given cover in terms of cocycles for this cover, i.e.\ to show that for any type $X$ with for each $x:X$ an inhabited type $Y(x)$ and a group $G(x)$, we have that $H^1(X,Y,G) = \check{H}^1(X,Y,G)$.




\begin{lemma}\label{first-cech-has-section-vanish}
Assume given a type $X$ with for each $x:X$ an inhabited type $Y(x)$ and a group $G(x)$. If we merely have $\Pi_{x:X}Y(x)$ then $\check{H}^1(X,Y,G)$ is a singleton.
\end{lemma}

\begin{proof}
  Assume given $t: \Pi_{x:X} Y(x)$ and $\delta:\Pi_{x:X}G(x)^{Y(x)^2}$ a cocycle, we need to show it is cohomologous to $0$. It is enough to consider $\gamma:\Pi_{x:X}G(x)^{Y(x)}$ defined by $\gamma_x(y) = \delta_x(t_x,y)$.
\end{proof}



We define a map $\Phi$ from $H^1(X,Y,G)$ to $\check{H}^1(X,Y,G)$.

\begin{lemma}\label{phi-well-defined}
Assume given a type $X$ with for each $x:X$ an inhabited type $Y(x)$ and a group $G(x)$. Given $\alpha:\Pi_{x:X}\B G(x)$ and $\beta:\Pi_{x:X}\alpha(x)^{Y(x)}$, we define $\phi(\alpha,\beta):\Pi_{x:X}G(x)^{Y(x)^2}$ by $\phi(\alpha,\beta)_x(y_0,y_1) = \beta_x(y_0)^{-1}\cdot\beta_x(y_1)$. Then we have that:

\begin{enumerate}[(i)]
\item $\phi(\alpha,\beta)$ is a cocycle.
\item Given another $\beta':\Pi_{x:X}\alpha(x)^{Y(x)}$, we have that $\phi(\alpha,\beta)$ and $\phi(\alpha,\beta')$ are cohomologous.
\item We have an induced map $\Phi : H^1(X,Y,G)\to \check{H}^1(X,Y,G)$ defined by $\Phi(\alpha) = \phi(\alpha,\beta)$ for any $\beta:\Pi_{x:X}\alpha(x)^{Y(x)}$.
\end{enumerate}
\end{lemma}

\begin{proof}
As follows:

\begin{enumerate}[(i)]
\item Follows from direct computation.
\item To show that $\phi(\alpha,\beta)$ and $\phi(\alpha,\beta')$ are cohomologous, we consider $\gamma_x(y) := \beta'_x(y)^{-1}\cdot\beta_x(y)$. Given $x:X$ and $y_0,y_1:Y(x)$ we indeed have:
\[\phi(\alpha,\beta')_x(y_0,y_1)\cdot\gamma_x(y_1) = (\beta'_x(y_0)^{-1}\cdot \beta'_x(y_1))\cdot (\beta'_x(y_1)^{-1}\cdot\beta_x(y_1)) = \beta'_x(y_0)^{-1}\cdot\beta_x(y_1)\]
\[\gamma_x(y_0)\cdot\phi(\alpha,\beta)_x(y_0,y_1) = (\beta'_x(y_0)^{-1}\cdot \beta_x(y_0))\cdot(\beta_x(y_0)^{-1}\cdot\beta_x(y_1)) = \beta'_x(y_0)^{-1}\cdot\beta_x(y_1)\]
\item By \Cref{CechConditionEquivalentStatement}, for any $\alpha:H^1(X,Y,G)$ there exists a $\beta$ as above. By (ii) the class of $\phi(\alpha,\beta)$ in $\check{H}^1(X,Y,G)$ does not depend on the choice of such a $\beta$.
\end{enumerate}
\end{proof}
\begin{definition}
Recall that given a group $G$, a $G$-pseudotorsor is a type with a transitive and free right action of $G$ on $X$, and a $G$-torsor is an inhabited $G$-pseudotorsor.
\end{definition}

Now we will define a map $\Psi$ from $\check{H}^1(X,Y,G)$ to $H^1(X,Y,G)$.

\begin{lemma}\label{psi-well-defined}
Assume given an inhabited type $Y$ and a group $G$, as well as $\delta:G^{Y^2}$ a cocycle. 
We define $\psi(\delta) = \{\gamma:G^Y\ |\ \forall y_0,y_1.\, \gamma(y_0)\cdot\gamma(y_1)^{-1} = \delta(y_0,y_1)\}$. Then we have that:

\begin{enumerate}[(i)] 
  \item\label{Hdef} We can define $H:\psi(\delta)^Y$ by $H(y) = \lambda y'.\, \delta(y',y)$.
\item The type $\psi(\delta)$ can be given the structure of a $G$-torsor.
\item Given $\delta$ and $\delta'$ cocycles with $\iota:G^Y$ such that for all $y_0,y_1:Y$ we have $\iota(y_0)\cdot\delta(y_0,y_1) = \delta'(y_0,y_1)\cdot\iota(y_1)$, we have $\psi(\delta)=\psi(\delta')$.
\item We have an induced map $\Psi : \check{H}^1(X,Y,G)\to H^1(X,Y,G)$ defined by $\Psi(\delta) = \lambda x.\, \psi(\delta_x)$.
\end{enumerate}
\end{lemma}

\begin{proof}
We prove this as follows:

\begin{enumerate}[(i)]
\item We just need to check that for all $\bar{y},y_0,y_1$ we indeed have $\delta(y_0,\bar{y})\cdot\delta(y_1,\bar{y})^{-1} = \delta(y_0,y_1)$, but this follows from $\delta$ being a cocycle.

\item 
  $\psi(\delta)$ is inhabited by (i) and the assumption that $Y$ is inhabited. 
  We define the action of $g:G$ on $\gamma:\psi(\delta)$ by $\gamma\cdot g = \lambda y.\, \gamma(y)\cdot g$.
Note this action is well-defined and free. We will show it is also transitive.

Assume $\gamma,\gamma':\psi(\delta)$, then we claim that $g=\gamma(y)^{-1}\cdot\gamma'(y)$ does not depend on $y$. This follows from the observation that for any $y_0, y_1:Y$, $\gamma(y_0)\cdot\gamma(y_1)^{-1} = \delta_x(y_0,y_1) = \gamma'(y_0)\cdot\gamma'(y_1)^{-1}$. Since $Y$ is inhabited this gives us an element $g:G$ such that $\gamma(y)\cdot g = \gamma'(y)$ for all $y:Y$, which gives transitivity of our action. 

\item Observe that the map $\psi(\delta)\to \psi(\delta')$ sending $\gamma$ to $\lambda y.\, \iota(y)\cdot\gamma(y)$ is an equivalence of torsors.

\item From (ii), we get that $\psi(\delta):\B G$. So given $\delta$ a cocycle we have that $\Psi(\delta) = \lambda x.\, \psi(\delta_x)$ indeed gives an element in $H^1(X,G)$. From (iii) we have that cohomologous cocycles give the same element. From (i) we see that we have $\Pi_{x:X}\psi(\delta_x)^{Y(x)}$, so by \Cref{CechConditionEquivalentStatement} we indeed get an element in $H^1(X,Y,G)$. 
\end{enumerate}
\end{proof}

Now we prove the two maps are inverse to each other.

\begin{lemma}\label{PhiCircPsi}
  For $\Phi$ and $\Psi$ as above, we have that $\Phi\circ \Psi$ is the identity on $\check H^1(X,Y,G)$. 
\end{lemma}

\begin{proof}
  It is enough to prove that given a cocycle $\delta$, for all $x:X$ with $y_0,y_1:Y(x)$ we have that $H_x(y_0)^{-1}\cdot H_x(y_1) = \delta_x(y_0,y_1)$ where $H_x : Y(x)\to \psi(\delta_x)$ is defined as in \ref{Hdef} of \Cref{psi-well-defined}. As $H_x(\bar{y}) = \lambda y.\delta_x(y,\bar{y})$ it is sufficient to check that $(\lambda y.\delta_x(y,y_0))\cdot\delta_x(y_0,y_1) = \lambda y.\delta_x(y,y_1)$ which is clear as the action is defined pointwise.
\end{proof}

\begin{lemma}\label{PSiCircPhi}
  For $\Phi$ and $\Psi$ as above, we have that $\Psi\circ \Phi$ is the identity on $H^1(X,Y,G)$. 
\end{lemma}

\begin{proof}
Let $\alpha:\Pi_{x:X}\B G(x)$ with $\beta:\Pi_{x:X}\alpha(x)^{Y(x)}$. We must show that for all $x:X$ we have 
$\alpha(x) = \psi(\phi(\alpha,\beta)_x)$,
where
\[\psi(\phi(\alpha,\beta)_x) = \{\gamma:G(x)^{Y(x)}\ |\ \forall y_0,y_1.\, \gamma(y_0)\cdot\gamma(y_1)^{-1} = \beta_x(y_0)^{-1}\cdot\beta_x(y_1)\}\]

We define $f:\alpha(x)\to \psi(\phi(\alpha,\beta)_x)$ by $f(p) = \lambda y.\, \beta_x(y)^{-1}\cdot p$. $f$ is well-defined as for all $y_0,y_1:Y(x)$ we have that:
\[f(p,y_0)\cdot f(p,y_1)^{-1} = \beta_x(y_0)^{-1}\cdot p \cdot (\beta_x(y_1)^{-1}\cdot p)^{-1} = \beta_x(y_0)^{-1}\cdot\beta_x(y_1)\]
Also $f$ commutes with the group action. We shall show it is an equivalence to conclude. 

In the other direction, assume given $\gamma:\psi(\phi(\alpha,\beta)_x)$. Then we have that $\beta_x(y)\cdot\gamma(y):\alpha(x)$ does not depend on the choice of $y:Y(x)$ by the hypothesis on $\gamma$, and since $Y(x)$ is inhabited this defines an element $g(\gamma):\alpha(x)$.

Next we check that $g(f(p)) = p$, for any $p:\alpha(x)$. Since we want to prove a proposition we can assume $y:Y(x)$, then we need to prove that $\beta_x(y)\cdot (\beta_x(y)^{-1}\cdot p) = p$ which is clear. Finally we check that for any $\gamma:\psi(\phi(\alpha,\beta)_x)$, we have $f(g(\gamma)) = \gamma$. Using that $g(\gamma)$ can be computed using any $y:Y(x)$, it is sufficient to prove that $\beta_x(y)^{-1}\cdot \beta_x(y) \cdot \gamma(y) = \gamma(y)$.
\end{proof}

\begin{corollary}\label{non-abelian-chech-is-sheaf-generic}
Assume given a type $X$ with for each $x:X$ an inhabited type $Y(x)$ and a group $G(x)$. Then $H^1(X,Y,G) = \check{H}^1(X,Y,G)$.
\end{corollary}

\begin{corollary}\label{non-abelian-chech-is-sheaf-generic-ayclic-cover}
Assume given a type $X$ with for each $x:X$ an inhabited type $Y(x)$ and a group $G(x)$. If $H^1(\Sigma_{x:X}Y(x), G\circ\pi_X) = 0$, then $H^1(X,G) = \check{H}^1(X,Y,G)$.
\end{corollary}

\section{Abelian higher \v{C}ech cohomology}\label{app-abelian-cech}
\label{abelian-higher-cech}
In this section, we give a condition under which cohomology and \v Cech cohomology agree. 

\begin{lemma}\label{ZeroCohomologyAgree}
  Assume given a type $X$ with for each $x:X$ an inhabited type $Y(x)$ and an abelian group $A(x)$. Then there is a natural isomorphism $\check H^0(X,Y, A) = H^0(X, A)$. 
\end{lemma}

\begin{proof}
We need to prove that the type of maps:
\[\{\alpha:\Pi_{x:X}A(x)^{Y(x)}\ |\ \forall x,y_0,y_1.\, \alpha_x(y_0)=\alpha_x(y_1)\}\]
is naturally isomorphic to $\Pi_{x:X}A(x)$. This follows from each $Y(x)$ being inhabited.
\end{proof}

\begin{lemma}\label{cech-coefficient-lemma}
Assume given a type $X$ with for each $x:X$ an inhabited type $Y(x)$ and an abelian group $A(x)$. Then $\check{H}^n(X,Y,\lambda x.\, A(x)^{Y(x)})=0$ for all $n\geq 1$.
\end{lemma}

\begin{proof}
Indeed assume given:
\[\alpha : \Pi_{x:X} Y(x)^{n+1}\to A(x)^{Y(x)}\]
such that $\delta(\alpha) = 0$, i.e. for all $x:X$ and $y_0,\hdots, y_{n+1},y:Y(x)$ we have that:
\[\Sigma_{i=0}^{n+1}(-1)^i\alpha(x,y_0,\hdots,\widehat{y_i},\hdots ,y_{n+1},y) = 0\]
Then we define:
\[\beta : \Pi_{x:X} Y(x)^{n}\to A(x)^{Y(x)}\]
\[\beta(x,y_0,\hdots,y_{n-1},y) = (-1)^n\alpha(x,y_0,\hdots,y_{n-1},y,y)\]
and then:
\[\delta(\beta)(x,y_0,\hdots,y_{n},y) = (-1)^n\Sigma_{i=0}^{n} (-1)^i \alpha(x,y_0,\hdots,\hat{y_i},\hdots,y_n,y,y) \]
\[= \alpha(x,y_0,\hdots,y_n,y)\]
so $\delta(\beta) = \alpha$.
\end{proof}

\begin{definition}\label{cech-cover-abstract}
 Assume given a type $X$ with for each $x:X$ an abelian group $A(x)$. A \v Cech cover for $X,A$ is a family of inhabited types $S(x)$ depending on $x:X$ such that 
 we have $H^n(X,\lambda x. A(x)^{S(x)^k}) = 0$  for all $n,k\geq 1$.
 \end{definition}




\begin{lemma}\label{inductive-definition-cohomology-general}
Assume given a type $X$ and for each $x:X$ an Abelian group $A(x)$, with a \v Cech cover $S$. Then for all $n:\N$ we have an exact sequence:
\[H^{n}(X,\lambda x.A(x)^{S(x)}) \to H^{n}(X,L)\to H^{n+1}(X,A)\to 0\]
natural in $A$, where $L(x) = A(x)^{S(x)}/A(x)$.
\end{lemma}

\begin{proof}
  Since $H^{n+1}(X,\lambda x.A(x)^{S(x)}) = 0$ for all $n$, we can immediately conclude from the long exact cohomology sequence.
\end{proof}

We will go on to show that the above sequence is also exact if we replace the cohomology by the \v Cech cohomology for a \v Cech cover. We need a helper lemma first:

\begin{lemma}\label{long-exact-cech-cohomology-general}
Assume given a type $X$ and for each $x:X$ a short exact sequence of abelian groups
\[0\to A(x)\to B(x)\to C(x)\to 0.\]
Also assume given a \v Cech cover $S$ for $X,A$. 
Then there is a long exact sequence of \v{C}ech cohomology groups:
\[\check{H}^0(X,S,A) \to\check{H}^0(X,S,B) \to\check{H}^0(X,S,C) \to\check{H}^1(X,S,A) \to\check{H}^1(X,S,B) \to\check{H}^1(X,S,C) \to\cdots \]
Moreover this long exact sequence is natural in the short exact sequence.
\end{lemma}

\begin{proof}
  Since $H^1(X,\lambda x.A(x)^{S(x)^k}) = 0$ for all $k\geq 1$,
  the short exact sequence induces a short exact sequence of \v Cech complexes. 
  Then we use the long exact cohomology sequence induced by such a short exact sequence of complexes.
\end{proof}

\begin{lemma}\label{inductive-definition-cech-cohomology-general}
Assume given a type $X$ with for each $x:X$ an abelian group $A(x)$ and $S$ a \v{C}ech cover for $X,A$. Then for all $n:\N$ we have an exact sequence:
\[\check{H}^{n}(X,S,\lambda x.\, A(x)^{S(x)}) \to \check{H}^{n}(X,S,L)\to \check{H}^{n+1}(X,S,A)\to 0\]
natural in $A$ where $L(x)=A(x)^{S(x)}/A(x)$.
\end{lemma}

\begin{proof}
By \Cref{long-exact-cech-cohomology-general}, it is enough to prove $\check{H}^{n+1}(X,S,\lambda x.\, A(x)^{S(x)}) = 0$. 
This is \Cref{cech-coefficient-lemma}.
\end{proof}
%

\section{Combinatorial intervals}
\label{combinatorialIntervalSection}
In this section, we give combinatorial results on the chain complex corresponding to an interval. 

\begin{remark}
  Fix $n:\mathbb N$. Consider the simplicial complex $\mathbb I_n^\sim$ whose vertices are elements of $\mathrm{Fin}(2^n)$ and only contains simplices of numbers whose pairwise distance is $\leq 1$. 
  Note that the set $\mathbb I_n^{\sim k}$ in \Cref{description-Cn-simn} is the set of elementary $k$-chains of $\mathbb I_n^\sim$ as in \parencite[Def VI.2.1]{EilenbergSteenrod}.
\end{remark}   

\begin{definition}{\cite[Def VI.2.3]{EilenbergSteenrod}}
  We define the ordered chain complex $C_k$ associated to $\mathbb I_n^{\sim}$ as follows: for each $k$, the group $C_k$ is given by the free abelian group on $\mathbb I_n^{\sim k}$, and the map $\partial_k: C_k\to C_{k-1}$ is induced by 
  $$\partial_k(a_0,\hdots , a_k) = \sum\limits_{i=0}^k (-1)^i(a_0,\hdots, \widehat{a_i},\hdots, a_k).$$

  We define the alternating chain complex $D_k$ associated to $\mathbb I_n^\sim$ as follows: for each $k$, the group $D_k$ is obtained as quotient of $C_k$ by setting
  \begin{align*}
    (a_0, \hdots, a_k) - \mathrm{sgn}(\sigma) (a_{\sigma(0)} , \hdots, a_{\sigma(k)})=0 &\text{ for all permutations } \sigma \text{ on } \mathbb N_{\leq k} \\
    (a_0, \hdots, a_k) = 0 &\text{ whenever } a_i = a_j \text{ for some } i\neq j
  \end{align*}
  where $\mathrm{sgn}(\sigma)$ is the sign of the permutation $\sigma$.
\end{definition}

Using \cite[Lemmas VI.6.5 and VI.6.6]{EilenbergSteenrod}, one can see that the alternating chain complex defined above agrees with the one defined in \cite[Def VI.6.8]{EilenbergSteenrod}.

\begin{remark}\label{RmkTrivialDk}
As any tuple in $\mathbb I_n^{\sim k}$ contains at most two distinct elements, $D_k$ is trivial for $k\geq 2$. 
\end{remark}

\begin{definition}\label{DfnExactSequence}
For a given group $G$ and natural number $n$, we are interested in the following sequence:
\begin{equation}\label{EqSequence}
    \begin{tikzcd}
      0 \arrow[r,"d_{-2}"]& G \arrow[r,"d_{-1}"]& 
      G^{\mathbb I_n^{\sim 0}  } \arrow [r , "d_0"]     & 
      G^{\mathbb I_n^{\sim 1}  } \arrow [r , "d_1"]     & 
      \cdots                     \arrow [r , "d_{k-2}"] & 
      G^{\mathbb I_n^{\sim k-1}} \arrow [r , "d_{k-1}"] & 
      G^{\mathbb I_n^{\sim k  }} \arrow [r , "d_k"]     & 
      G^{\mathbb I_n^{\sim k+1}} \arrow [r , "d_{k+1}"] & 
      \cdots
    \end{tikzcd}
  \end{equation}
  with $d_k(f)(a_0, \hdots , a_{k+1}) = \prod\limits_{i=0}^{k+1} f(a_0 , \hdots, \widehat {a_i} , \hdots, a_{k+1})^{(-1)^i}$. Note that in general, this sequence is a sequence of pointed sets. If $G$ is an abelian group and we have the usual alternating sum formula for $d_k$. 
\end{definition}

\begin{lemma}\label{LemmaExactnessIntervalApproxFirstTerms}
  For any group $G$, the sequence in \Cref{EqSequence} is exact at 
  $G,G^{\mathbb I_n^{\sim 0}},$ and $G^{\mathbb I_n^{\sim 1}}$.
\end{lemma}

\begin{proof}
  \begin{itemize}
    \item
  As $\mathbb I_n$ is inhabited, $G \to G^{\mathbb I_n^{\sim0}}$ is injective, thus we have exactness at $G$. 
\item 
Suppose $\alpha : G^{\I_n^{\sim0}}$ is a cocycle. 
  Then $\alpha(a) = \alpha(b)$ whenever $|a - b|\leq 1$. 
  But as all elements of $\mathrm{Fin}(2^n)$ are related by steps of size $1$, $\alpha$ is constant.
  Thus we have exactness at $G^{\mathbb I_n^{\sim 0}}$. 
\item
  If $\alpha : \mathbb I_n^{\sim 1} \to G$ is a cocycle, then 
  $\alpha(a,a) = 1$ and $\alpha(a,b) = \alpha(b,a)^{-1}$ for all 
  $(a,b): \mathbb I_n^{\sim 1}$. Define 
  $\beta : \mathbb I_n^{\sim 0} \to G$ by 
 $$\beta(a) = \alpha(a-1,a)\cdot \alpha (a-2,a-1) \cdot \hdots \cdot\alpha(0,1).$$
  Then $\beta(a) \cdot \beta(a)^{-1} = 1 = \alpha(a,a)$, 
  and $\beta(a+1) \cdot \beta(a)^{-1} = \alpha(a,a+1)$, and hence 
  $\beta(a)\cdot \beta(a+1)^{-1} = \alpha(a,a+1)^{-1} = \alpha(a+1,a)$. 
  Thus $d_0(\beta) $ and $\alpha$ agree on all of $\mathbb I_n^{\sim 1}$
  and we have exactness at $G^{\mathbb I_n^{\sim1}}$.
\end{itemize}
\end{proof}

 \begin{lemma}\label{LemmaExactnessIntervalApproxLaterTerms}
   For any abelian group $G$, the sequence in \Cref{EqSequence} is exact at $G^{\mathbb I_n^{\sim k}}$
  for $k\geq 2$. 
\end{lemma} 

\begin{proof}
  The sequence in \Cref{EqSequence} is given by applying $\mathrm{Hom}_{\mathrm{Ab}}(-,G)$ to the ordered chain complex $C_k$.
  By \parencite[Theorem VI.6.10]{EilenbergSteenrod}, this ordered chain complex is homotopy equivalent to the alternating chain complex $D_k$. Then $\mathrm{Hom}_{\mathrm{Ab}}(D_k,G)$ is trivial for $k\geq 2$, as $D_k$ was trivial by \Cref{RmkTrivialDk}.
  We conclude that the sequence in \Cref{EqSequence} is exact at $G^{\mathbb I_n^{\sim k}}$.
\end{proof}

\printbibliography

\end{document}